\documentclass[12pt,reqno]{article}

\usepackage[usenames]{color}
\usepackage{amssymb}
\usepackage{amsmath}
\usepackage{amsthm}
\usepackage{amsfonts}
\usepackage{amscd}
\usepackage{graphicx}

\usepackage[colorlinks=true,
linkcolor=webgreen,
filecolor=webbrown,
citecolor=webgreen]{hyperref}

\definecolor{webgreen}{rgb}{0,.5,0}
\definecolor{webbrown}{rgb}{.6,0,0}

\usepackage{color}
\usepackage{fullpage}
\usepackage{float}

\usepackage{latexsym}

\newcommand{\braces}{\genfrac{\lbrace}{\rbrace}{0pt}{}}

\newcommand{\unsigned}{\genfrac{[}{]}{0pt}{}}

\begin{document}

\theoremstyle{plain}
\newtheorem{theorem}{Theorem}
\newtheorem{corollary}[theorem]{Corollary}
\newtheorem{proposition}{Proposition}
\newtheorem{lemma}{Lemma}
\newtheorem{example}{Examples}
\newtheorem{remark}{Remark}

\begin{center}
{\large\bf Identities for a new family of Bernoulli-type polynomials}

\vskip 1cm

{\large
Kunle Adegoke \\
Department of Physics and Engineering Physics, \\ Obafemi Awolowo University, 220005 Ile-Ife, Nigeria \\
\href{mailto:adegoke00@gmail.com}{\tt adegoke00@gmail.com}

\vskip 0.15 in

Robert Frontczak \\
Independent Researcher,\\
 72764 Reutlingen, Germany \\
\href{mailto:robert.frontczak@web.de}{\tt robert.frontczak@web.de}

\vskip 0.15 in

Taras Goy \\
Faculty of Mathematics and Computer Science \\
Vasyl Stefanyk Carpathian National University \\
76018 Ivano-Frankivsk, Ukraine \\
\href{mailto:taras.goy@pnu.edu.ua}{\tt taras.goy@pnu.edu.ua}
}

\end{center}

\vskip .15 in

\begin{abstract}
In 2023, Alexanian and Kuznetsov introduced and studied a new sequence of polynomials involving Bernoulli numbers. 
The aim of this paper is to extend the theory on these Bernoulli-type polynomials. Hereby, we approach the polynomials from two 
different angles: we use generating functions to prove new algebraic properties resulting in connections of the new polynomials with Stirling numbers of the second kind and also with Fibonacci numbers. In addition, we derive various results based on binomial transforms theory. This approach will yield combinatorial identities involving harmonic numbers and Catalan numbers, as well as new identities for Bernoulli numbers arising as special cases.
\end{abstract}



\section{Introduction}

Bernoulli numbers $(B_n)_{n\geq 0}$ constitute one of the most important sequences in number theory and combinatorics. They arise naturally in numerous areas of mathematics, including the evaluation of power sums, the theory of special functions and the study of arithmetic properties of integers. Following the standard convention (see, e.g., \cite{Apostol}), they are defined by the exponential generating function
\begin{equation}\label{def_B}
\sum_{n=0}^\infty B_n \frac{z^n}{n!} = \frac{z}{e^z - 1}, \qquad |z|<2\pi. 
\end{equation}

A classical extension of Bernoulli numbers is provided by the Bernoulli polynomials $B_n(x)$, defined for $x\in\mathbb{C}$ through the generating function
\begin{equation}\label{def_Bx}
\sum_{n=0}^\infty B_n(x) \frac{z^n}{n!} = \frac{z e^{xz}}{e^z - 1},  \qquad |z|<2\pi. 
\end{equation} 
Clearly, $B_n=B_n(0)$. By comparing coefficients in \eqref{def_B} and \eqref{def_Bx}, one obtains the explicit representation
\begin{equation*}
B_n(x) = \sum_{k=0}^n \binom{n}{k} B_k x^{n-k},
\end{equation*}
as well as the addition formula
\begin{equation*}
B_n(x+y) = \sum_{k=0}^n \binom{n}{k} B_k(x)y^{n-k}.
\end{equation*}
The rich algebraic and arithmetic structure of Bernoulli numbers and polynomials has attracted considerable attention over decades, 
resulting in an extensive literature devoted to their properties, generalizations, and connections with other important number sequences. Among the more recent contributions in this direction, we mention the works of Dilcher and Vignat \cite{DiVi}, Agoh \cite{Agoh1,Agoh2}, Alzer and Yakubovich \cite{Alzer}, Wang and Chu \cite{WaChu}, Frontczak \cite{Frontczak}, Frontczak and Tomovski \cite{FroTom}, Frontczak and Goy \cite{FroGoy}, Adegoke et al. \cite{Adegoke}, Guo and Chu \cite{GuoChu}, Kellner \cite{Kellner1,Kellner2}, and Li and Chu \cite{LiChu}, among others. 

A related family of polynomials was introduced by Alexanian and Kuznetsov \cite{Alex} in 2023 in their investigation of the Barnes double gamma function. In the course of that study, the authors considered two polynomial sequences closely connected with Bernoulli numbers. One of these sequences, which we denote by $Q_n(x)$, is defined as
\begin{equation}\label{def}
Q_n(x) = \sum_{k=0}^n \binom{n}{k} B_k B_{n-k} x^k,\qquad n\geq0.
\end{equation}

In Section 2 of \cite{Alex}, several fundamental properties of these polynomials were established. We briefly recall some of them that will be useful in what follows. First, the definition immediately gives $Q_n(0)=B_n$. Moreover, for $n\geq 1$, the values at $x=1$ satisfy
$$
Q_n(1) = - n B_{n-1}-(n-1)B_n,
$$
which is a nonlinear recurrence relation due to Euler. Furthermore, the degree and structure of $Q_n(x)$ depend on the parity of the index. For even $n$, $Q_n(x)$ is a polynomial of degree $n$, whereas, for odd indices, the vanishing of the Bernoulli numbers $B_{2m+1}$ for 
$m\geq 1$ yields
$$
Q_{2n+1}(x) = - \frac{2n+1}{2}\, x (1+x^{2n-1})B_{2n}.
$$
The first few polynomials in this family are
$$Q_0(x) = 1, \qquad Q_1(x) = - \frac{1}{2} (1+x), \qquad Q_2(x) = \frac{1}{6} (1+3x+x^2 ),$$
$$Q_3(x) = - \frac{1}{4}x (1+x), \qquad Q_4(x) = -\frac{1}{30} (1-5x^2+x^4 ),$$
$$Q_5(x) = \frac{1}{12}x (1+x^3), \qquad Q_6(x) = \frac{1}{84} (2-7x^2-7x^4+2x^6),
$$
and so forth. An additional symmetry property, readily deduced from \eqref{def}, is 
\begin{equation}\label{Q_n(1/x)}
Q_n\Big(\frac{1}{x}\Big) = \frac{Q_n(x)}{x^{n}}.
\end{equation}
The exponential generating function of $Q_n(x)$ can be obtained directly from \eqref{def_B} and \eqref{def_Bx}. 
Namely, as shown in \cite[Proposition 2.1(i)]{Alex},
\begin{equation}\label{gen_fkt}
Q(z) = \sum_{n=0}^\infty Q_n(x) \frac{z^n}{n!} = \frac{x z^2}{(e^{z}-1)(e^{xz}-1)}, \qquad |z|<2\pi,
\end{equation}
where the convergence condition is understood for fixed $x$ (with the usual interpretation at removable singularities).
Alexanian and Kuznetsov also derived the recurrence relation \cite[Proposition 2.1, (iii)]{Alex}
$$Q_n(x) = - \frac{1}{x} \sum_{k=1}^n \binom{n}{k} \frac{(1+x)^{k+2}-1-x^{k+2}}{(k+1)(k+2)} \,Q_{n-k}(x),$$
together with two identities expressing $Q_n(x)$ in terms of the ordinary Bernoulli polynomials defined in \eqref{def_Bx}. \\

The purpose of the present paper is to develop further the theory of the polynomials $Q_n(x)$ and to establish new connections with several classical combinatorial and number-theoretic sequences. Our approach is based primarily on exponential generating functions and binomial transforms, which provide a systematic framework for deriving identities and structural relations for this polynomial family. In particular, we investigate connections with Stirling numbers of the second kind, Fibonacci and Lucas numbers, harmonic numbers and Catalan numbers. 
These connections yield a collection of new identities, including several formulas for Bernoulli numbers as special cases. Thus, our results extend the collection of known properties of $Q_n(x)$ and provide additional links between Bernoulli numbers and other classical sequences.

\section{Basic properties of $Q_n(x)$}

This section is devoted to further basic properties of the polynomial family $Q_n(x)$. In particular, we establish several identities involving binomial transforms, which will play an important role in the subsequent development. We begin with a generalization of 
Equation (2.7) in \cite{Alex}.

\begin{lemma}
For all $p,x\in\mathbb{C}$, we have
\begin{equation}\label{Qx_with_p}
\sum_{k=0}^n \binom{n}{k} Q_k(x) (1+p)^{n-k} = \sum_{k=0}^n \binom{n}{k} (-1)^k Q_k(-x) p^{n-k}.
\end{equation}
In particular,
\begin{equation}\label{Qx_bin_tran}
\sum_{k=0}^n \binom{n}{k} Q_k(x) = (-1)^n Q_n(-x).
\end{equation}
\end{lemma}
\begin{proof}
By replacing $x$ with $-x$ and $z$ with $-z$ in the generating function \eqref{gen_fkt}, we obtain
$$
\sum_{n=0}^\infty (-1)^n Q_n(-x) \frac{z^n}{n!} = \frac{-x z^2}{(e^{-z}-1)(e^{xz}-1)} = e^{z} \frac{x z^2}{(e^{z}-1)(e^{xz}-1)}.
$$
Multiplying both sides by $e^{pz}$, we arrive at
\begin{align*}
&\left (\sum_{n=0}^\infty p^n \frac{z^n}{n!} \right ) \!\left (\sum_{n=0}^\infty (-1)^n Q_n(-x) \frac{z^n}{n!}\right )\\ 
&\qquad\qquad\qquad= \sum_{n=0}^\infty \sum_{k=0}^n \binom{n}{k} (-1)^k Q_k(-x) p^{n-k} \frac{z^n}{n!}= e^{(1+p)z} \frac{x z^2}{(e^{z}-1)(e^{xz}-1)} \\
&\qquad\qquad\qquad= \left (\sum_{n=0}^\infty (1+p)^n \frac{z^n}{n!} \right )\!\left (\sum_{n=0}^\infty Q_n(x) \frac{z^n}{n!}\right ) = \sum_{n=0}^\infty \sum_{k=0}^n \binom{n}{k} Q_k(x) (1+p)^{n-k} \frac{z^n}{n!}.
\end{align*}

Applying the Cauchy product formula for series to both sides and comparing the coefficients of $z^n/n!$ yields \eqref{Qx_with_p}. The particular case \eqref{Qx_bin_tran} follows by setting $p=0$.
\end{proof}

\begin{remark}
The binomial-transform identity \eqref{Qx_bin_tran} generalizes the well-known result
\begin{equation}\label{Bernoulli_conv}
\sum_{k=0}^n \binom{n}{k} B_k = (-1)^n B_n,
\end{equation}
which follows by taking $x=0$.
\end{remark}

The preceding result also leads to another useful binomial-transform identity.
\begin{lemma}
For all nonzero $x\in\mathbb{C}$, we have
\begin{equation}\label{Qx_bin_tran2}
\sum_{k=0}^n \binom{n}{k} \frac{Q_k(x)}{x^k} = \frac{Q_n(-x)}{x^n}.
\end{equation}
\end{lemma}
\begin{proof} 
The result follows by replacing $x$ with $1/x$ in \eqref{Qx_bin_tran} and then applying \eqref{Q_n(1/x)}.
\end{proof}

\begin{theorem}
For every integer $n\geq2$ and every $x\in\mathbb{C}$, we have
\begin{equation}\label{Qx_one_param}
\sum_{k=0}^{n-1} \binom{n}{k} (-1)^{k} Q_{k}(x) \big( (1+x)^{n-k} - x^{n-k} - 1 \big) = n(n-1) x (1+x)^{n-2}.
\end{equation}
In particular,
\begin{equation}\label{Qx_param_1}
\sum_{k=0}^{n-1} \binom{n}{k} (-1)^k  \big ( 2^{n-k}-2\big ) Q_k (1) = n(n-1) 2^{n-2}
\end{equation}
and
\begin{equation}\label{Qx_param_2}
\sum_{k=0}^{n-1} \binom{n}{k} (-1)^k  \big ( 3^{n-k} - 2^{n-k} - 1 \big ) Q_k (2)= 2n(n-1) 3^{n-2}.
\end{equation}
\end{theorem}
\begin{proof}
For $p\ne 0$, the generating function \eqref{gen_fkt}, together with the substitution $z\mapsto pz$, gives 
$$
\sum_{n=0}^\infty (-1)^n Q_n\!\left (\frac{x}{p} \right )p^n \frac{z^n}{n!} = e^{(p+x)z} \frac{px z^2}{(e^{pz}-1)(e^{xz}-1)}.
$$
Furthermore,
$$
(e^{pz}-1)(e^{xz}-1) = \sum_{n=1}^\infty \big ((p+x)^n - p^n - x^n\big ) \frac{z^n}{n!}.
$$
Multiplying the preceding generating-function identity by this expression, we obtain
\begin{align*}
&\left ( 1 + \sum_{n=1}^\infty (-1)^n Q_n \left (\frac{x}{p} \right )\,p^n \frac{z^n}{n!}\right )\!\left ( \sum_{n=1}^\infty \big ((p+x)^n 
- p^n - x^n\big ) \frac{z^n}{n!} \right ) \\
&\qquad = \sum_{n=1}^\infty \big((p+x)^n - p^n - x^n\big) \frac{z^n}{n!} \\
&\qquad\quad + \sum_{n=2}^\infty \sum_{k=1}^{n-1} \binom{n}{k} (-1)^k Q_k\!\left (\frac{x}{p} \right )p^k\big ( (p+x)^{n-k}-(p^{n-k}+x^{n-k})\big) \frac{z^n}{n!} \\
&\qquad = \sum_{n=2}^\infty \sum_{k=0}^{n-1} \binom{n}{k} (-1)^k Q_k \left (\frac{x}{p} \right )p^k\big ( (p+x)^{n-k}-p^{n-k}-x^{n-k}\big ) \frac{z^n}{n!}.
\end{align*}
Applying the Cauchy product formula, the left-hand side becomes
$$px z^2 e^{(p+x)z} = p x \sum_{n=2}^\infty (p+x)^{n-2} \frac{z^n}{(n-2)!} = p x \sum_{n=2}^\infty n(n-1)(p+x)^{n-2} \frac{z^n}{n!}.$$
Comparing the coefficients of $z^n/n!$ yields
\begin{equation*}
\sum_{k=0}^{n-1} \binom{n}{k} (-1)^k Q_k \!\left (\frac{x}{p} \right ) p^k \big( (p+x)^{n-k}-p^{n-k}-x^{n-k}\big) = n(n-1)px (p+x)^{n-2}.
\end{equation*} 
Finally, by dividing both sides by $p^n$ and then replacing $x/p$ by $x$, we can eliminate the parameter $p$ and obtain the result.
The special cases follow by setting $x=1$ and $x=2$, respectively.
\end{proof}

The next result gives an identity involving the derivative of the polynomials $Q_n(x)$.
\begin{proposition}
For all $n\geq 0$ and all nonzero $x\in\mathbb{C}$, we have
\begin{equation}\label{Qx_derivative}
\sum_{k = 0}^n \binom{n}{k} \frac{(-1)^{n-k}}{ x^{k}} \frac{d}{dx} Q_{k} (x) = \sum_{k = 0}^n \binom{n}{k}  \frac{Q_k(x)}{x^{k+1}} \big((-1)^{n-k} -B_{n-k}\big).
\end{equation}
\end{proposition}
\begin{proof}
Differentiating the generating function \eqref{gen_fkt} with respect to $x$, we obtain
$$
\frac{d}{dx} \left ( \frac{x z^2}{(e^{z}-1)(e^{xz}-1)} \right ) = \frac{z^2}{(e^{z}-1)(e^{xz}-1)} - e^{xz}\frac{x z^3}{(e^{z}-1)(e^{xz}-1)^2}.
$$
Multiplying both sides by $e^{-xz}$ and rearranging gives
$$
\left ( \sum_{n=0}^\infty \frac{d}{dx} Q_{n} (x) \frac{z^n}{n!} \right ) e^{-xz} 
= \frac{1}{x} e^{-xz} \frac{x z^2}{(e^{z}-1)(e^{xz}-1)} - \frac{1}{x} \frac{xz}{e^{xz}-1} \frac{xz^2}{(e^{z}-1)(e^{xz}-1)}.
$$
Using the generating functions for $Q_n(x)$ and $B_n(x)$, we can rewrite this identity as
\begin{align*}
&\sum_{n=0}^\infty \sum_{k=0}^n \binom{n}{k} \frac{d}{dx} Q_{k} (x) (-1)^{n-k} x^{n-k} \frac{z^n}{n!} \\
&\quad = \frac{1}{x} \sum_{n=0}^\infty \sum_{k=0}^n \binom{n}{k} Q_{k} (x) (-1)^{n-k} x^{n-k} \frac{z^n}{n!} 
- \frac{1}{x} \sum_{n=0}^\infty \sum_{k=0}^n \binom{n}{k} Q_{k} (x) B_{n-k} x^{n-k} \frac{z^n}{n!}.
\end{align*} 
Comparing the coefficients of $z^n/n!$ and dividing by $x^n$ yields \eqref{Qx_derivative}.
\end{proof}

We now turn to a useful decomposition of $Q_n(x)$ resulting from the vanishing of odd-indexed Bernoulli numbers.
\begin{lemma}
For every integer $n\geq1$, we have
\begin{equation}\label{imhvkgk}
Q_n(x) = \sum_{k=0}^{\lfloor n/2\rfloor} \binom{n}{2k} B_{2k}B_{n-2k} x^{2k} - \frac{nx}{2}B_{n-1}.
\end{equation}
\end{lemma}
\begin{proof}
This follows immediately from the definition \eqref{def}, since $B_{2k+1}=0$ for every $k\geq1$. Thus, the only possible odd-indexed contribution in \eqref{def} comes from the term corresponding to $k=1$.
\end{proof}

The above decomposition allows us to describe the real and imaginary parts of $Q_n(x)$ at purely imaginary arguments.
\begin{lemma}\label{s9rmbu9} 
Let $i=\sqrt{-1}$ denote the imaginary unit. If $n$ is a non-negative integer and $x$ is a real, then
\begin{align}
	\Re\,Q_n (ix) &= \sum_{k = 0}^{\left\lfloor {n/2} \right\rfloor } {(- 1)^k \binom{n}{2k} B_{2k} B_{n - 2k} x^{2k} }\label{px3xaat},\\
	\Im\,Q_n (ix)
	&= \begin{cases}
	0,&\text{$n=0$;} \\ 
	-\frac{nx}{2} B_{n - 1},&\text{otherwise;}  
	\end{cases}\label{ubs4960}\\
	\Re\,Q_n (-ix) &= \sum_{k = 0}^{\left\lfloor {n/2} \right\rfloor} {(- 1)^k \binom{n}{2k} B_{2k} B_{n - 2k} x^{2k} }\label{hjzhmaq},
	\end{align}
	and
	\begin{equation}\label{jh52ztt}
	\Im\,Q_n (-ix)
	= \begin{cases}
	0,&\text{$n=0$;} \\ 
	\frac{n x}{2} B_{n - 1},&\text{otherwise.}
	\end{cases}
	\end{equation}
\end{lemma}
\begin{proof}
Substituting $ix$ into \eqref{imhvkgk} and using $i^{2k}=(-1)^k$ gives \eqref{px3xaat} and \eqref{ubs4960}. The remaining identities follow similarly by replacing $i$ with $-i$.
\end{proof}

\begin{remark}
The identities in Lemma \ref{s9rmbu9} provide a convenient way of expressing evaluations of $Q_n(x)$ at purely imaginary arguments in terms of Bernoulli numbers. We will use this observation repeatedly in what follows.
\end{remark}

The same decomposition also yields a simple relation between $Q_n(x)$ and $Q_n(-x)$.
\begin{lemma}
If $n$ is a non-negative integer and $x\in\mathbb{C}$, then
\begin{equation}\label{kta4732}
Q_n (- x) = \begin{cases}
 1,&\text{$n=0$;} \\ 
 Q_n (x) + n x B_{n - 1},&\text{otherwise.}  \\ 
 \end{cases}
\end{equation}
\end{lemma}
\begin{proof}
For $n=0$, the identity follows from $Q_0(x)=1$. For $n\geq1$, it is an immediate consequence of \eqref{imhvkgk}, together with $B_1=-1/2$.
\end{proof}

As another application of the preceding identities, we obtain a family of relations involving only Bernoulli numbers.
\begin{proposition}
If $n$ is a non-negative integer and $p\in\mathbb{C}$, then
\begin{equation}\label{Ber_p}
\sum_{k = 1}^n k \binom{n}{k} (1 + p)^{n - k} B_{k - 1} = \sum_{k = 1}^n (- 1)^{k - 1} k \binom{n}{k} p^{n - k} B_{k - 1}.
\end{equation}
In particular,
\begin{equation}\label{Ber_p_special}
\sum_{k = 1}^{2n} k \binom{2n}{k} 2^k B_{k - 1} = 0.
\end{equation}
\end{proposition}
\begin{proof}
Combining \eqref{kta4732} with \eqref{Qx_with_p} results in
\begin{equation*}
\sum_{k=0}^n \binom{n}{k} \big(Q_k(-x)-k x B_{k-1} \big) (1+p)^{n-k} = \sum_{k=0}^n \binom{n}{k} (-1)^k \big(Q_k(x)+k x B_{k-1} \big) p^{n-k}.
\end{equation*}
The sums involving $Q_n(x)$ cancel out and \eqref{Ber_p} follows. Finally, setting $p=-1/2$ and replacing $n$ with $2n$ in \eqref{Ber_p}, 
then multiplying both sides by $2^{2n}$, yields \eqref{Ber_p_special}.
\end{proof}

We conclude this section with a generalization of the binomial-transform identity \eqref{Qx_bin_tran} involving Stirling numbers of the second kind. Recall that these numbers, denoted by $\braces{n}{k}$ are the coefficients in the expansion
$$x^n = \sum_{k=0}^n \braces{n}{k} (x)_k,$$
where $(x)_k$ is the falling factorial defined by $(x)_{0}=1,(x)_{n}=x (x-1)\cdots (x-n+1)$.

\begin{proposition}
If $n$ and $r$ are non-negative integers, then
\begin{equation}\label{fklzm2k}
\sum_{k = 0}^n k^r \binom{{n}}{k} Q_{n - k} (x) = \sum_{k = 0}^r (- 1)^{n-k} k! \binom{n}{k}\braces{r}{k} Q_{n - k} (- x),
\end{equation}
where terms with $k>n$ are understood to be zero. In particular, for $n\geq1$,
\begin{equation*}
\sum_{k = 0}^n k \binom{{n}}{k} Q_{n - k} (x) = (- 1)^{n - 1} n Q_{n - 1} (- x)
\end{equation*}
and, for $n\geq2$, 
\begin{equation*}
\sum_{k = 0}^n k^2 \binom{{n}}{k} Q_{n - k} (x) = (- 1)^{n - 1} n \big( Q_{n - 1} ( - x) - (n - 1)Q_{n - 2} (- x) \big).
\end{equation*}
Furthermore, for $n\geq r+1$, we have
\begin{equation}\label{Bernoulli_stirling}
\sum_{k=0}^{n-1} k^r (n - k) \binom{n}{k} B_{n - k - 1} = (- 1)^{n - 1} \sum_{k=0}^r (- 1)^k k! (n - k)\binom{n}{k}\braces{r}{k}B_{n - k - 1}.
\end{equation}
\end{proposition}
\begin{proof}
In \eqref{Qx_with_p}, substitute $p=-e^t$. Then differentiating both sides $r$ times with respect to $t$ and subsequently setting $t=0$, 
we use the well-known identity
\begin{equation*}
\left. {\frac{d^r}{{dp^r }}\left( {1 - e^p } \right)^k } \right|_{p = 0} = (- 1)^k k!\braces{r}{k}.
\end{equation*}
to obtain
\begin{align*}
\sum_{k=0}^n (-1)^k k!\binom{n}{k} \braces{r}{k} Q_{n-k}(x) = (-1)^n \sum_{k=0}^n k^r\binom{n}{k} Q_{n-k}(-x).
\end{align*}
Replacing $x$ with $-x$ and rearranging gives \eqref{fklzm2k}. The first two particular cases follow by taking $r=1$ and $r=2$, respectively.
Finally, comparing the coefficients of $x$ on both sides of \eqref{fklzm2k}, and using the fact that the coefficient of $x$ in $Q_m(x)$ 
is $mB_1B_{m-1}$ for $m\geq1$, we arrive at \eqref{Bernoulli_stirling}.
\end{proof}

\begin{remark}
The identity \eqref{fklzm2k} provides a generalization of the binomial-transform relation \eqref{Qx_bin_tran} and complements several known identities involving Bernoulli numbers and Stirling numbers of the second kind. For instance, the following identities are known:		 
\begin{equation*}
\sum_{k = 1}^n (- 1)^k \braces{n}{k} \frac{k!}{k + 1} = B_n,
\end{equation*}
which comes from \cite{GuoQi}, and 
\begin{equation*}
\sum_{k = 1}^n (- 1)^{k-1} \braces{n}{k} \frac{k!}{k + 1} H_k = \frac{n}{2} B_{n-1},
\end{equation*}
which is Proposition 2.2 in \cite{Kellner1}. The last identity involves harmonic numbers $H_n$ which will be discussed in the next section.
\end{remark}

\section{More combinatorial identities}

We begin by recalling some standard definitions concerning harmonic numbers. The ordinary harmonic numbers $H_n$ and the odd harmonic numbers 
$O_n$ are defined by
\begin{equation*}
H_n = \sum_{k=1}^{n} \frac{1}{k} \quad\text{and}\quad O_n = \sum_{k=1}^{n}\frac{1}{2k-1},
\end{equation*}
respectively, with $H_0=O_0=0$. For complex arguments, harmonic numbers can be expressed in terms of the digamma function through
$$\psi(z) = H_{z-1} - \gamma,$$
where $\psi(z)=\Gamma'(z)/\Gamma(z)$ is the psi or digamma function and $\gamma$ and $\gamma$ denotes the Euler-Mascheroni constant. 
This identity is understood away from the poles of the digamma function.

The following integral evaluations will be useful in deriving our first result.
\begin{lemma}\label{j5d7kdb}
If $r$ is a non-negative integer, then
\begin{equation}\label{hiigp9e}
\int_0^1 (1 + x)^r \ln (1 + x)\,dx = \frac{1 - 2^{r + 1}}{(r + 1)^2} + \frac{2^{r + 1}}{r + 1}\ln 2
\end{equation}
and
\begin{equation}\label{mhlgo8i}
\int_0^1 x^r \ln (1 + x)\,dx
=\frac1{r+1} 
\begin{cases}
 H_{r + 1} - H_{(r + 1)/2} ,&\text{$r$ is odd;} \\ 
 H_{r + 1} - 2\,O_{(r + 2)/2} + 2\ln 2,&\text{$r$ is even.} \\ 
\end{cases} 
\end{equation}
\end{lemma}
\begin{proof}
The first identity follows directly by the substitution $t=1+x$ and integration by parts. For the second identity, integration by parts gives
\[ \int_0^1x^r\ln(1+x)\,dx = \frac{\ln 2}{r+1} - \frac{1}{r+1}\int_0^1\frac{x^{r+1}}{1+x}\,dx. \]
The result now follows by expanding the rational function using
\[ \frac{x^{r+1}}{1+x} = x^r - x^{r-1} + \cdots + (-1)^r x + \frac{(-1)^{r+1}}{1+x} \]
and simplifying the resulting harmonic sums.
\end{proof}

We next apply these integral identities to the binomial-transform relation \eqref{Qx_with_p}.
\begin{proposition}
If $n$ is a non-negative integer, then
\begin{equation}\label{Qn2k_id}
\sum_{k = 0}^n \binom{n}{k}\frac{2^k}{k + 1}  Q_{n - k}(x)
= (- 1)^n \sum_{k = 0}^{\left\lfloor {n/2} \right\rfloor } \binom{n}{2k}\frac{Q_{n - 2k} (- x)}{2k + 1}.
\end{equation}
In particular,
\begin{equation}\label{!}
\sum_{k = 1}^n  \binom{n}{k} \frac{k2^{n - k}}{n - k + 1} B_{k - 1}
= (- 1)^{n - 1} \sum_{k = 0}^{\left\lceil {n/2} \right\rceil - 1}\binom{n}{2k} \frac{n - 2k}{2k + 1} {B_{n - 2k - 1}}.
\end{equation}
\end{proposition}
\begin{proof}
Multiply both sides of \eqref{Qx_with_p} with $\ln(1+p)$, termwise integrate with respect to $p$ from $0$ to $1$ using Lemma~\ref{j5d7kdb}. Equate the irrational parts from both sides.
\end{proof}

Note that, for $n\geq 2$, for LHS of \eqref{!} we have
$$
\sum_{k = 1}^n  \binom{n}{k} \frac{k 2^{n - k}}{n - k + 1} B_{k - 1} = \frac{n}{2}.
$$

\begin{corollary}
If $n\geq 1$ is an integer, then
\begin{equation}\label{Qn2k_special}
\sum_{k = 0}^{\left\lfloor {n/2} \right\rfloor} \binom{n}{2k} \frac{B_{n-2k}}{2k + 1} = \frac{(-1)^n}{2}.
\end{equation}
\end{corollary}
\begin{proof}
Insert $x=0$ in \eqref{Qn2k_id} to get
$$
\sum_{k = 0}^n \binom{n}{k} \frac{2^k}{k + 1} B_{n - k}=(- 1)^n \sum_{k = 0}^{\left\lfloor {n/2} \right\rfloor} \binom{n}{2k} \frac{B_{n - 2k}}{2k + 1}.
$$
The left-hand side equals $1/2$ for every $n\geq1$. Indeed, this follows by comparing coefficients in
$$\frac{z}{e^z-1}\cdot\frac{e^{2z}-1}{2z} = \frac{e^z+1}{2}.$$
The desired identity follows.
\end{proof}

\begin{remark}
Identities \eqref{Qn2k_id} and \eqref{Qn2k_special} remind us of a result of Alzer and Yakubovich \cite[Theorem 2.2]{Alzer} concerning Bernoulli polynomials:
\begin{equation*}
\sum_{k = 0}^{\left\lfloor {n/2} \right\rfloor } \binom{n}{2k} \frac{4^{n-2k}}{2k+1} B_{n - 2k}(x) 
= (-1)^n\sum_{j=0}^n\binom{n}{j} (-2)^{j} E_j(2x) = 2^n E_n(2x-1/2),
\end{equation*}
where $E_n(x)$ denotes the $n$th Euler polynomial, defined for $|t|<\pi$ by the generating function
$$
\frac{2e^{xt}}{e^t+1} = \sum_{n=0}^{\infty} E_n(x) \frac{t^n}{n!}.
$$
\end{remark}

We now present a more general family of identities obtained by applying transformation formulas for binomial sums.

\begin{proposition}\label{htnnmt2}
Let $n$ be a non-negative integer and let $u\in\mathbb{C}$ be such that the binomial coefficients occurring below are well-defined and nonzero. Then
\begin{align}\label{Comp}
&\sum_{k = 0}^n \binom{n}{k} \binom{2k + u}{( 2k + u)/2} \binom{k + u}{u/2}^{- 1} \frac{Q_{n - k} (x)}{2^k} \nonumber\\
&\qquad\qquad\qquad\qquad = (- 1)^n \sum_{k = 0}^{\left\lfloor {n/2} \right\rfloor} \binom{n}{2k} \binom{2k}{k}\binom{k + u/2}{k}^{-1} 
\frac{Q_{n - 2k} (- x)}{2^{2k}}.
\end{align}
In particular, if $u$ is a real number, then
\begin{equation*}
\sum_{k = 0}^{n} \binom{n}{k}\binom{2k + u}{k + u/2}\binom{k + u}{u/2}^{ - 1} \frac{B_{n - k}}{2^k}  
= (- 1)^{n} \sum_{k = 0}^{\left\lfloor {n/2} \right\rfloor} \binom{n}{2k} \binom{2k}{k}\binom{{k + u/2}}{k}^{- 1} \frac{B_{n - 2k}}{2^{2k}}.
\end{equation*}
\end{proposition}
\begin{proof}
With \eqref{Qx_with_p} in mind, apply \cite[Eq.~(36)]{Adegoke1} with
\begin{equation}\label{fl851vf}
f(k) = \binom{n}{k} Q_{n-k}(x),\qquad g(k) = (-1)^{n-k} \binom{n}{k} Q_{n-k}(x),
\end{equation}
and parameters $r=n$, $s=m=0$ and $p(k)=k=q(k)$. The relation \eqref{Qx_with_p} provides the required connection between the two sequences. The second identity follows by comparing the coefficients of $x$ in the first one.
\end{proof}

A further generalization is obtained by considering two independent parameters.
\begin{proposition}
Let $n$ be a non-negative integer and let $u,v\in\mathbb{C}$ be such that the binomial coefficients below are well-defined and nonzero. Then
\begin{equation}\label{uv_id}
\sum_{k = 0}^n \binom{n}{k} \binom{k + u + v}{u}^{- 1} Q_{n - k} (x)
= (- 1)^n \frac{u}{v + 1} \sum_{k = 0}^n \binom{n}{k} \binom{k + u + v}{v + 1}^{- 1} Q_{n - k} (- x).
\end{equation}
\end{proposition}
\begin{proof}
This identity follows from \cite[Eq. (29)]{Adegoke1}, applied with the same choice of sequences and parameters as in the proof of 
Proposition~\ref{htnnmt2}, together with the binomial-transform relation stated in \eqref{Qx_with_p}.	
\end{proof}

\begin{corollary}
For every integer $n\geq2$ and every admissible real number $u$, we have
\begin{equation}\label{n90hrhs}
\sum_{k = 1}^{2n - 1} \binom{2n-1}{k} \binom{k + 2u + 1}{u + 1}^{-1} B_{2n - k - 1} = 0.
\end{equation}
In particular, for every integer $n\geq1$, we have the Bernoulli number identities
\begin{equation*}
\sum_{k = 0}^{2n - 1} \binom{2n-1}{k} \frac{B_{2n - k - 1}}{k+1} = 0
\end{equation*}
and
\begin{equation}\label{teaky75}
\sum_{k = 0}^{2n - 1} \binom{2n-1}{k}  \binom{2k}{k} \frac{B_{2n - k - 1}}{2^{2k}} = 0.
\end{equation}
\end{corollary}
\begin{proof}
Setting $v=u$ in \eqref{uv_id}, we obtain
\[ \sum_{k=0}^{2n-1} (2n-k)\binom{2n}{k} \binom{k+2u+1}{u+1}^{-1}B_{2n-k-1}=0. \]
For $n\geq2$, the term corresponding to $k=0$ vanishes because $B_{2n-1}=0$. This gives \eqref{n90hrhs}.
The first particular identity follows by setting $u=0$. The second follows by setting $u=-1/2$ and using
$$\binom{k}{1/2} = 2^{2k+1} \binom{2k}{k}^{-1} {\pi}^{-1}.$$
The case $n=1$ in the two particular identities follows directly from $B_1=-1/2$.
\end{proof}

We conclude this section with two identities involving harmonic numbers. They are obtained by differentiating the parameter-dependent 
identity \eqref{n90hrhs}.

\begin{proposition}
If $n$ is an even non-negative integer, then
\begin{equation}\label{krb2rfr}
\sum_{k = 0}^{n - 1} \binom{n-1}{k} \binom{2k}{k} \frac{H_k - O_k}{2^{2k}} B_{n - k - 1}= 0 
\end{equation}
and
\begin{equation}\label{io8cqoo}
\sum_{k = 0}^{n - 1} \binom{n}{k+1} H_k B_{n - k - 1} = - 2\sum_{k = 0}^{n - 1} \binom{n}{k+1}\frac{B_{n - k - 1}}{k + 1}.
\end{equation}
\end{proposition}
\begin{proof}
Differentiating \eqref{n90hrhs} with respect to $u$, and using  
\begin{equation*}
\frac{d}{du} \binom{k + 2u + 1}{u + 1}^{- 1} = \binom{k + 2u + 1}{u + 1}^{- 1} \big( H_{u + 1} + H_{u + k} - 2H_{k + 2u + 1} \big)
\end{equation*}
to obtain
\begin{equation}\label{ojminz9}
\sum_{k = 1}^{n - 1} (n - k) \binom{n}{k} \binom{k + 2u + 1}{u + 1}^{- 1} \big( 2H_{2u + k + 1} - H_{k + u} \big) B_{n - k - 1} = 0.
\end{equation}
First, setting $u=-1/2$ and using $H_{k-1/2}=2O_k-2\ln2$, we find $2H_k-H_{k-1/2}=2(H_k-O_k)+2\ln2.$ Moreover,
$\binom{k}{1/2}^{-1}=\pi2^{-2k-1} \binom{2k}{k}$. Since the coefficients of $H_k-O_k$ and $\ln2$ are rational, we may compare the 
rational and logarithmic parts of the resulting identity. This gives \eqref{krb2rfr}. Next, setting $u=0$ in \eqref{ojminz9}, we have
$2H_{k+1}-H_k=H_k+\frac{2}{k+1}$ and $\binom{k+1}{1}^{-1}=\frac{1}{k+1}$. Consequently,
\[ \sum_{k=0}^{n-1} \frac{n-k}{k+1}\binom{n}{k}\! \left(H_k+\frac{2}{k+1}\right)\! B_{n-k-1}=0,\]
which is equivalent to \eqref{io8cqoo}.
\end{proof}

\section{Connections with Fibonacci and Lucas numbers}

In this section, as well as in the following one, we investigate connections between the polynomials $Q_n(x)$ and Fibonacci and Lucas numbers. Recall that the Fibonacci numbers $F_n$ and the Lucas numbers $L_n$ are defined, for $n\in\mathbb Z$, by the recurrence relations
\begin{align*}
F_n = F_{n-1}+F_{n-2},& \quad n\geq 2,\quad F_0=0,\, F_1=1,\\
L_n = L_{n-1}+L_{n-2},& \quad  n\geq 2, \quad L_0=2, \, L_1=1.
\end{align*}
Their Binet formulas are given by
\begin{equation}\label{Binet}
F_n = \frac{\alpha^n - \beta^n}{\alpha - \beta}, \qquad L_n = \alpha^n + \beta^n, \quad n\in\mathbb Z,
\end{equation}
with $\alpha=\frac{1+\sqrt 5}2$ being the golden ratio and $\beta=-\frac{1}{\alpha}$. In particular, for negative indices,
$F_{-n} = (-1)^{n-1}F_n$ and $L_{-n} = (-1)^n L_n$. These sequences are indexed as {A000045} and {A000032}, respectively,  in the On-Line Encyclopedia of Integer Sequences \cite{OEIS}. 

We begin with two identities connecting binomial transforms of $Q_n(x)$ with Fibonacci and Lucas numbers.
 
\begin{proposition}
If $n$ is a non-negative integer, then
\begin{equation}\label{FQ_1}
\sum_{k=0}^n \binom{n}{k} Q_k(x) F_{n-k} = (-1)^{n+1} \sum_{k=0}^n \binom{n}{k} Q_k(-x) F_{n-k}
\end{equation}
and
\begin{equation}\label{LQ_1}
\sum_{k=0}^n \binom{n}{k} Q_k(x) L_{n-k} = (-1)^{n} \sum_{k=0}^n \binom{n}{k} Q_k(-x) L_{n-k}.
\end{equation}
In particular,
\begin{equation*}\label{FLQ_special1}
\sum_{k=0}^{2n} \binom{2n}{k} B_k F_{2n-k} = 0 \qquad\text{and}\qquad \sum_{k=0}^{2n+1} \binom{2n+1}{k} B_k L_{2n+1-k} = 0.
\end{equation*}
\end{proposition}
\begin{proof}
Work with \eqref{Qx_with_p} and insert, in turn, $p=-\alpha$ and $p=-\beta$. Use the relation $\alpha+\beta=1$ and combine according to the Binet formulas \eqref{Binet}.
\end{proof}

\begin{remark}
The identities in \eqref{FLQ_special1} can equivalently be written as
$$\sum_{k=0}^{n} \binom{2n}{2k} B_{2k} F_{2n-2k} = n F_{2n-1}$$
and 
$$\sum_{k=0}^{\left\lfloor {(2n+1)/2} \right\rfloor } \binom{2n+1}{2k} B_{2k} L_{2n-2k+1} = \frac{2n+1}{2} L_{2n}.$$
These forms follow by separating the even- and odd-indexed Bernoulli numbers and using $B_1=-1/2$.
\end{remark}

The preceding identities admit another formulation involving Fibonacci and Lucas numbers with doubled indices.
\begin{proposition}
Let $G_n$ denote either $F_n$ or $L_n$. If $n$ is a non-negative integer, then
\begin{equation}\label{FQ_2}
\sum_{k=0}^n \binom{n}{k} Q_k(x) G_{2n-2k} = \sum_{k=0}^n \binom{n}{k} (-1)^k Q_k(-x) G_{n-k}.
\end{equation}
In particular, setting $x=0$ gives
\begin{equation}\label{FLQ_special2}
\sum_{k=0}^{n} \binom{n}{k} B_k G_{2n-2k} = \sum_{k=0}^n \binom{n}{k} (-1)^k B_k G_{n-k}.
\end{equation}
\end{proposition}
\begin{proof}
Work again with \eqref{Qx_with_p} and insert, in turn, $p=\alpha$ and $p=\beta$. Use the relations $\alpha^2=\alpha+1$ and $\beta^2=\beta+1$, and combine according to the Binet formulas \eqref{Binet}. 
\end{proof}

\begin{corollary}
If $n$ is a non-negative integer, then
\begin{equation}\label{FLQ_special3}
\sum_{k=0}^{n} \binom{2n}{2k} B_{2k} F_{4n-4k} = n F_{2n-1} (L_{2n-1}+2).
\end{equation}
\end{corollary}
\begin{proof}
Apply \eqref{FLQ_special2} with $G_n=F_n$ and combine the resulting identity with \eqref{FLQ_special1} and the well-known relation
$F_n L_n = F_{2n}.$
\end{proof}

\begin{remark}
Additional identities involving Fibonacci numbers can be obtained by choosing other algebraic relations satisfied by $\alpha$ and $\beta$. 
For example, applying 
\begin{gather*}
1 - \alpha^3 = - 2\alpha, \qquad 1 - \beta^3 = - 2\beta, \qquad 1 + \alpha^3 = 2\alpha^2, \qquad 1 + \beta^3 = 2\beta^2, \\
1 + 2\alpha = \alpha^3, \qquad 1 + 2\beta = \beta^3, \qquad 1 + 3\alpha^3 = 2\alpha^4, \qquad 1 + 3\beta^3 = 2\beta^4,
\end{gather*}
a variety of other interesting relations between the polynomials $Q_n(x)$ (resp. Bernoulli numbers) and Fibonacci numbers may be obtained 
from \eqref{Qx_with_p} or \eqref{Ber_p}.
\end{remark}

The next result is a direct consequence of the decomposition \eqref{imhvkgk}.

\begin{lemma}\label{iuowjjd}
If $n$ is a positive integer, then
\begin{equation}\label{q4848t4}
Q_n (\sqrt 5 ) = \sum_{k = 0}^{\left\lfloor {n/2} \right\rfloor} \binom{n}{2k} 5^k B_{2k} B_{n - 2k} - \frac{n\sqrt 5}{2} B_{n - 1}.
\end{equation}
In particular, for $n\geq1$,
\begin{equation}\label{l8ans6i}
Q_{2n} (\sqrt 5 ) = \sum_{k = 0}^n \binom{2n}{2k} 5^k B_{2k} B_{2n - 2k}  
\end{equation}
and
\begin{equation}\label{emo38ik}
Q_{2n - 1} (\sqrt 5 ) =  \frac{1-2n}{2} \big( 5^{n-1}+\sqrt{5} \big ) B_{2n - 2}.
\end{equation}
\end{lemma}
\begin{proof}
Setting $x=\sqrt5$ in \eqref{imhvkgk} gives \eqref{q4848t4}. The even-indexed case follows from $B_{2n-1}=0$ for $n\geq2$. 
For the odd-indexed case, all terms in the sum in \eqref{q4848t4} vanish except the one corresponding to $2k=2n-2$. Together with the last term, this gives \eqref{emo38ik}.
\end{proof}

We now establish a generating-function identity that provides a direct connection between $Q_n(x)$ and Fibonacci numbers.

\begin{theorem}\label{Qx_Fib_thm}
For  every integer $n\geq 1$ and every  $x\in\mathbb{C}$, we have
\begin{equation}\label{Fib_Q}
\sum_{k = 0}^n \binom{n}{k} \left (\frac{2x}{\sqrt{5}}\right )^k F_k  Q_{n-k} (2x) 
=  \frac{2 x n}{\sqrt{5}} \sum_{k=0}^{n-1} \binom{n-1}{k} \left (\frac{2 x \beta}{\sqrt{5}}\right )^k B_{n-1-k}.
\end{equation}
In particular, 
\begin{equation}\label{i794yva}
\sum_{k = 0}^n \binom{n}{k} F_k Q_{n-k} (\sqrt{5}) = n \sum_{k=0}^{n-1} \binom{n-1}{k} \beta^k B_{n-1-k}
\end{equation}
and
\begin{equation*}
\sum_{k = 0}^n \binom{n}{k} 2^k F_k  Q_{n-k} (2 \sqrt{5}) = 2 n \sum_{k=0}^{n-1} \binom{n-1}{k} (2\beta)^k B_{n-1-k}.
\end{equation*}
\end{theorem}
\begin{proof}
First, we observe that we can express the generating function of $Q_n(x)$ as
$$
\sum_{n=0}^\infty Q_n(x) \frac{z^n}{n!} = \frac{x z^2}{4} e^{-(1+x)z/2} \frac{1}{\sinh(z/2) \sinh(xz/2)}.
$$
On the other hand, the exponential generating function of the Fibonacci numbers is
$$
\sum_{n=0}^\infty F_n \frac{z^n}{n!} = \frac{2}{\sqrt{5}} e^{z/2}\sinh(\sqrt{5}z/2).
$$
Therefore,
\begin{align*}
\left (\sum_{n=0}^\infty F_n \left (\frac{2x}{\sqrt{5}}\right )^n \frac{z^n}{n!}\right )\left (\sum_{n=0}^\infty Q_n(2x) \frac{z^n}{n!} \right ) &= \frac{x}{\sqrt{5}} z^2 e^{(-(1+2x)/2 + x/\sqrt{5})z} \frac{1}{\sinh(z/2)} \\
&= \frac{x}{\sqrt{5}} z^2 e^{(2x\beta/\sqrt{5}-1/2) z} \frac{2}{e^{z/2}-e^{-z/2}} \\
&= \frac{2x}{\sqrt{5}} z e^{2x\beta/\sqrt{5}z} \frac{z}{e^z-1} \\
&= \frac{2x}{\sqrt{5}} z \left (\sum_{n=0}^\infty \left (\frac{2x \beta}{\sqrt{5}}\right )^n \frac{z^n}{n!}\right )\left (\sum_{n=0}^\infty B_n \frac{z^n}{n!} \right ). 
\end{align*}
The result follows from the Cauchy product.
\end{proof}

The preceding theorem yields several identities involving only Bernoulli and Fibonacci numbers.

\begin{corollary}
If $n$ is a positive integer, then
\begin{equation*}
\sum_{k = 0}^n \binom{n}{k} F_{n - k} \sum_{j = 0}^{\left\lfloor {k/2} \right\rfloor } \binom{k}{2j} 5^j B_{2j} B_{k - 2j}  
 = \frac{n}{2}\sum_{k = 0}^{n - 1} \binom{n - 1}{k} L_k B_{n - 1 - k}.
\end{equation*}
\end{corollary}
\begin{proof}
Substitute \eqref{q4848t4} into \eqref{i794yva}. Using $B_1=-1/2$ and $2\beta^k=L_k-\sqrt5F_k,$ we obtain
\begin{align*}
&\sum_{k = 0}^n \binom{{n}}{k} F_{n - k} \sum_{j = 0}^{\left\lfloor {k/2} \right\rfloor } \binom{k}{2j} 5^j  B_{2j} B_{k - 2j} 
+ \sqrt 5 \sum_{k = 1}^n k \binom{{n}}{k} F_{n - k} B_1 B_{k - 1} \\
&\qquad\qquad\qquad  =  - \frac{n\sqrt 5}{2} \sum_{k = 0}^{n - 1} \binom{{n - 1}}{k} F_k B_{n - 1 - k} + \frac{n}{2}\sum_{k = 0}^{n - 1} \binom{{n - 1}}{k}L_k B_{n - 1 - k}.
\end{align*}
Separating the rational and irrational parts proves the assertion.
\end{proof}

\begin{corollary}
If $n$ is a positive integer, then
\begin{align*}
\sum_{k = 0}^{\left\lceil {(n+1)/2} \right\rceil } \binom{n}{{2k}} F_{n - 2k } B_{2k} 
	= \frac{n}{2} F_{n - 1} + \sum_{k = 0}^{n} \binom{{n}}{k} F_{n-k} B_{k}	
\end{align*}
and
\begin{align*}
&\sum_{k = 2}^{\left\lfloor {n/2} \right\rfloor } \binom{n}{2k} F_{n - 2k} \sum_{j = 0}^k \binom{2k}{2j} 5^j B_{2j} B_{2k - 2j}  \\
&\qquad\qquad\qquad = -F_{n} - \frac{n(n-1)}{4}F_{n +1} + \frac{n}{2}\sum_{k = 0}^{\left\lfloor (n-1)/2 \right\rfloor} \binom{n - 1}{2k} 
\big(5^k F_{n-2k-1} + L_{n-2k-1}\big) B_{2k}.
\end{align*}
\end{corollary}
\begin{proof}
We begin with \eqref{i794yva} and separate the even- and odd-indexed terms:
\begin{align*}
&\sum_{k=2}^{\left\lfloor {n/2} \right\rfloor} \binom{n}{2k}F_{n - 2k} Q_{2k} (\sqrt 5) + \sum_{k=2}^{\left\lceil {n/2} \right\rceil} 
\binom{n}{2k - 1} F_{n - 2k + 1} Q_{2k - 1} (\sqrt 5 ) \\
&\qquad\qquad\qquad = n\sum_{k = 0}^{n - 1} \binom{n - 1}{k} \beta^k B_{n - 1 - k}.
\end{align*}
We now substitute \eqref{l8ans6i} and \eqref{emo38ik}, together with $2\beta^k = -F_k\sqrt5 + L_k.$ Separating the rational and irrational parts, and isolating the initial terms, gives the two asserted identities.
\end{proof}

The algebraic relations between $\alpha$ and $\beta$ also yield useful identities involving evaluations of $Q_n(x)$ at these two numbers.

\begin{lemma}
If $n$ is a positive integer, then
\begin{gather}
Q_n (\alpha ) = \alpha ^n Q_n (- \beta ),\label{Lem8_1}\\
Q_n (\beta ) = \beta ^n Q_n (- \alpha ) \label{p6t2t3b},\\
Q_n (\alpha ) = \alpha ^n \left( Q_n (\beta ) + n\beta B_{n - 1} \right),\nonumber
\end{gather}
and
\begin{equation}
Q_n (\beta ) = \beta ^n \left( Q_n (\alpha ) + n \alpha B_{n - 1} \right).\nonumber
\end{equation}
\end{lemma}
\begin{proof}
Since $\alpha\beta=-1$, the reciprocal symmetry formula $Q_n(1/x)=x^{-n}Q_n(x)$ gives \eqref{Lem8_1} and \eqref{p6t2t3b}. The remaining identities follow immediately from \eqref{kta4732}.
\end{proof}

\begin{proposition}\label{ll2ch34}
If $n$ is a positive integer, then
\begin{equation*}
\sum_{k = 0}^{\left\lfloor {n/2} \right\rfloor} \binom{n}{2k} B_{2k} B_{n - 2k} F_{2k} = \frac{Q_n (\alpha ) - Q_n (\beta )}{\sqrt 5} 
+ \frac{n B_{n - 1}}{2}
\end{equation*}
and
\begin{equation*}
\sum_{k = 0}^{\left\lfloor {n/2} \right\rfloor} \binom{n}{2k} B_{2k} B_{n - 2k} L_{2k} = Q_n (\alpha ) + Q_n (\beta ) + \frac{n B_{n - 1}}{2}.
\end{equation*}
\end{proposition}
\begin{proof}
Applying \eqref{imhvkgk} with $x=\alpha$ and $x=\beta$, respectively, and taking the difference, we use
$\alpha^{2k}-\beta^{2k}=\sqrt5F_{2k}$ and $\alpha-\beta=\sqrt5$. The contribution of the linear term is
$$nB_1B_{n-1}(\alpha-\beta)=-\frac{n\sqrt5}{2}B_{n-1}.$$ Dividing by $\sqrt5$ and rearranging gives the first identity.
Similarly, adding the two evaluations and using $\alpha^{2k}+\beta^{2k}=L_{2k}$ and $\alpha+\beta=1$, gives the second identity.
We also note that these formulas follow from \eqref{def} and the Binet forms.
\end{proof}

\begin{corollary}
If $n$ is a positive integer, then both $\frac{1}{\sqrt5}(Q_n (\alpha ) - Q_n (\beta ))$ and $Q_n (\alpha ) + Q_n (\beta )$
are rational numbers.
\end{corollary}
\begin{proof}
This follows immediately from Proposition~\ref{ll2ch34}, since Bernoulli numbers, Fibonacci numbers, and Lucas numbers are rational 
or integer-valued.
\end{proof}

We conclude with two further convolution identities involving Fibonacci and Lucas numbers.

\begin{proposition}\label{fo91itt}
If $n$ is a positive integer, then
\begin{align}\label{nlfxkxu}
&\sum_{k = 0}^{n - 1} \binom{2n}{2k}\frac{F_{2k}}{5^k}\sum_{j = 0}^{n - k} \binom{2n - 2k}{2j} B_{2j} B_{2n - 2k - 2j} F_{2j} \nonumber \\
&\qquad\qquad = - n\sum_{k = 1}^{n} \binom{2n-1}{2k - 1} \frac{1 + L_{2n - 2k}}{5^k}{F_{2k - 1}} B_{2n - 2k} \nonumber \\
&\qquad\qquad\qquad\quad + 2nF_{2n - 1} \sum_{k = 1}^n \binom{2n - 1}{2k - 1} \frac{B_{2n - 2k}}{5^k} 
+ \frac{n(2n-1)}{2\cdot 5^n} \big(2F_{2n-1}-F_{2n-2}\big) 
\end{align}
and
\begin{align}\label{hqzrllh}
&\sum_{k = 1}^{n - 1} \binom{{2n - 1}}{{2k - 1}}\frac{F_{2k - 1}}{{5^k }}\sum_{j = 0}^{n - k} \binom{{2n - 2k}}{2j}B_{2j} B_{2n - 2k - 2j} L_{2j} \nonumber\\
&\qquad = - \frac{1}{2}\sum_{k = 0}^{n - 2} \binom{{2n - 1}}{2k}\frac{2n - 2k - 1}{5^k}F_{2k }B_{2n - 2k - 2}( {1 + F_{2n - 2k - 2} } )\nonumber\\
&\qquad\quad + \frac{{2n - 1}}{5}L_{2n - 2} \sum_{k = 0}^{n - 1} \binom{{2n - 2}}{2k}\frac{B_{2n - 2k - 2}}{5^k} - \frac{2}{{5^n }}F_{2n - 1}\nonumber\\
&\qquad\quad - \frac{(n-1)(2n-1)}{5^{n - 1}2}{F_{2n - 3}} + \frac{(2n - 1)(2n - 3)}{5^{n - 1} 2}F_{2n - 2}. 
\end{align}
\end{proposition}
\begin{proof}
Setting $x=-\alpha$ in \eqref{Fib_Q} and using \eqref{p6t2t3b}, we find
\begin{equation}\label{etobgug}
\sum_{k = 0}^n \binom{n}{k}\frac{{F_k }}{{(\sqrt 5 )^k }}Q_{n - k} ( \beta) = \frac{{\beta ^{n - 1} n}}{\sqrt 5 }\sum_{k = 0}^{n - 1} {\binom{{n - 1}}{k}\,\frac{B_{n - 1 - k}}{( {\sqrt 5 })^k }}.
\end{equation}
Similarly,
\begin{equation}\label{ewelpqf}
\sum_{k = 0}^n \binom{{n}}{k}(-1)^k\frac{{F_k }}{{\left( {\sqrt 5 } \right)^k }}Q_{n - k} ( \alpha  ) = -\frac{{\alpha ^{n - 1} n}}{{\sqrt 5 }}\,\sum_{k = 0}^{n - 1} {\binom{{n - 1}}{k}(-1)^k\,\frac{{B_{n - 1 - k} }}{{( {\sqrt 5 })^k }}}.
\end{equation}
Combining \eqref{etobgug} and \eqref{ewelpqf}, we obtain
\begin{align*}
&\sum_{k = 0}^n \binom{{n}}{k}\,(- 1)^k \,\frac{F_k}{{(\sqrt 5)^{k+1} }}{{\left(Q_{n - k} ( \alpha ) - (- 1)^k Q_{n - k} ( \beta ) \right)}} \nonumber\\
&\qquad\qquad\qquad = - \frac{n}{5}\sum_{k = 0}^{n - 1} \binom{{n - 1}}{k}(- 1)^k \frac{{B_{n - 1 - k} }}{{\left( {\sqrt 5 } \right)^k }}\,\left( \alpha^{n - 1} + (- 1)^k \beta^{n - 1} \right).
\end{align*}
Separating the even- and odd-indexed terms and using the Binet formulas gives
\begin{align*}
&\sum_{k = 0}^{\left\lfloor {n/2} \right\rfloor  - 1} {\binom{{n}}{{2k}}\frac{{F_{2k} }}{{5^k }}\frac{{\big( {Q_{n - 2k} ( \alpha) - Q_{n - 2k} ( \beta )} \big)}}{{\sqrt 5 }}} \\
&\qquad - \sum_{k = 1}^{\left\lceil {n/2} \right\rceil  - 1} {\binom{{n}}{{2k - 1}}\frac{{F_{2k - 1} }}{5^k }\left( {Q_{n - 2k + 1} ( \alpha ) + Q_{n - 2k + 1} ( \beta )} \right)}\\ 
&\qquad -  \begin{cases}
  - \dfrac{{3n}}{2}\dfrac{{F_{n - 1} }}{{5^{n/2} }},&\text{$n$ is even;} \\[8pt] 
 \dfrac{{2F_n }}{5^{(n + 1)/2}}+\dfrac n2\,\dfrac{F_{n-1}}{5^{(n-1)/2}},&\text{$n$ is odd,} \\ 
 \end{cases}\\
&\qquad =  - \frac{n}{5}L_{n - 1} \sum_{k = 0}^{\left\lfloor {(n - 1)/2} \right\rfloor } {\binom{{n - 1}}{2k}\frac{{B_{n - 1 - 2k} }}{5^k }}  + nF_{n - 1} \sum_{k = 1}^{\left\lceil {(n - 1)/2} \right\rceil } {\binom{{n - 1}}{2k - 1}\frac{B_{n - 2k} }{5^k}} .
\end{align*}
Finally, writing $2n$ and $2n-1$ for $n$, respectively, and applying Proposition \ref{ll2ch34}, we obtain \eqref{nlfxkxu} and \eqref{hqzrllh}.
\end{proof}

We conclude this section by remarking that many identities deduced from Theorem \ref{Qx_Fib_thm} allow further generalizations 
as the theorem itself can be generalized in the following manner.
\begin{theorem}
Let $j\geq 1$ be an integer. If $n$ is a positive integer, then 
\begin{equation*}
\sum_{k = 0}^n \binom{n}{k} \left (\frac{2x}{\sqrt{5} F_j}\right )^k F_{jk} Q_{n-k} (2 x) 
=  \frac{2 x n}{\sqrt{5}} \sum_{k=0}^{n-1} \binom{n-1}{k} \left ( \frac{L_j}{\sqrt{5}F_j} - 1 \right )^k x^k B_{n-1-k}.
\end{equation*}
In particular,
\begin{equation*}
\sum_{k = 0}^n \binom{n}{k} F_{jk} Q_{n-k} (\sqrt{5} F_j) 
= n F_j \sum_{k=0}^{n-1} \binom{n-1}{k} \beta^{j k} B_{n-1-k}.
\end{equation*}
\end{theorem}
\begin{proof}
The argument is analogous to that used in the proof of Theorem \ref{Qx_Fib_thm}. The relevant exponential generating function for the sequence $(F_{jn})_{n\geq0}$ is
$$\sum_{n=0}^\infty F_{jn}\frac{z^n}{n!} = \frac{2}{\sqrt5} e^{L_jz/2} \sinh\left(\frac{\sqrt5F_jz}{2}\right).$$
\end{proof}

\section{Identities associated with binomial transforms}

In this section, we establish a general identity involving the polynomials $Q_n(x)$ and present several applications based on
\eqref{Qx_bin_tran} and \eqref{Qx_bin_tran2}. We begin by recalling the basic definitions and properties of binomial transform pairs.

For nonnegative $n$, let $(s_n)_{n\geq 0}$ and $(\sigma_n)_{n\geq 0}$ be two sequences of complex numbers. The pair $\{s_n,\sigma_n \}$ 
is a binomial transform pair if 
\begin{equation*}
s_n = \sum_{k = 0}^n \binom{n}{k} \sigma_k \qquad\Longleftrightarrow\qquad \sigma_n = \sum_{k = 0}^n \binom{n}{k} (-1)^{n-k} s_k.
\end{equation*}
An equivalent symmetric form is
\begin{equation*}
s_n = \sum_{k = 0}^n \binom{n}{k} (-1)^k \sigma_k \qquad\Longleftrightarrow\qquad \sigma_n = \sum_{k = 0}^n \binom{n}{k} (-1)^k s_k,
\end{equation*}
and is sometimes called a binomial transform pair of the first kind, wheres the non-symmetric version is referred to as the binomial 
transform pair of the second kind. In addition, if the sequence $s_n$ satisfies the relation
\begin{equation}\label{self}
\sum_{k = 0}^n \binom{n}{k} (-1)^k s_k = s_n, \qquad n\geq0,
\end{equation}
then we say that $s_n$ is a self-inverse sequence. If 
\begin{equation}\label{anti_self}
\sum_{k = 0}^n \binom{n}{k} (-1)^k s_k = - s_n, \qquad n\geq0,
\end{equation}
then $s_n$ will be called an anti-self-inverse sequence.
\begin{theorem}\label{main_bt_thm}
Let $\{s_n,\sigma_n \}$ be a binomial transform pair. Then
\begin{equation}\label{bt}
\sum_{k = 0}^n \binom{n}{k} Q_{n - k}(x) s_k = (- 1)^n \sum_{k = 0}^n \binom{n}{k} Q_{n - k}(- x) \sigma_k.
\end{equation}
In particular,
\begin{equation}\label{th10_2}
\sum_{k = 0}^{n - 1} \binom{n-1}{k} B_{n - k - 1} s_k = (- 1)^{n - 1} \sum_{k = 0}^{n - 1} \binom{n-1}{k} B_{n - k - 1} \sigma_k.
\end{equation}
\end{theorem}
\begin{proof}
By the definition of a binomial transform pair, $s_k=\sum_{j=0}^k\binom{k}{j}\sigma_j$.	Substituting this expression into the left-hand side 
of \eqref{bt} and changing the order of summation gives
\begin{align*}
\sum_{k=0}^n \binom{n}{k} Q_{n-k}(x) s_k &= \sum_{j=0}^n \sigma_j \sum_{k=j}^n \binom{n}{k} \binom{k}{j} Q_{n-k}(x) \\
&= \sum_{j=0}^n\binom{n}{j}\sigma_j \sum_{\ell=0}^{n-j} \binom{n-j}{\ell} Q_{n-j-\ell}(x).
\end{align*}
The binomial-transform identity for $Q_n(x)$ in \eqref{Qx_bin_tran} yields
\[ \sum_{\ell=0}^{m}\binom{m}{\ell}Q_{m-\ell}(x) = (-1)^m Q_m(-x). \]
Consequently,
\[ \sum_{k=0}^n \binom{n}{k} Q_{n-k}(x) s_k = \sum_{j=0}^n \binom{n}{j} \sigma_j (-1)^{n-j} Q_{n-j}(-x), \]
which is precisely \eqref{bt}. To obtain \eqref{th10_2}, compare the coefficients of $x$ on both sides of \eqref{bt}, using the coefficient 
of $x$ in $Q_m(x)$ given by $mB_1B_{m-1}$.
\end{proof}

We continue with applications of Theorem \ref{main_bt_thm} involving special sequences, hereby stating each application in form of a proposition.

\begin{proposition}
If $n$ is an odd integer, then
\begin{equation}\label{q_odd_convolution}
\sum_{k = 0}^n \binom{n}{k} (- 1)^k Q_{n - k}(x) Q_k (x) = 0.
\end{equation}
\end{proposition}
\begin{proof}
From \eqref{Qx_bin_tran} we see that the sequences $\{(-1)^n Q_n(x),Q_n(-x)\}$ form a binomial transform pair of the second kind. 
From Theorem \ref{main_bt_thm} we get
\begin{equation*}
\sum_{k = 0}^n \binom{n}{k} (-1)^k Q_{n - k}(x) Q_k(x) = (- 1)^n \sum_{k = 0}^n \binom{n}{k} Q_{n - k}(- x) Q_k(-x).
\end{equation*}
The sum on the right is symmetric under the replacement $x\mapsto -x$. Since $n$ is odd, the displayed identity 
implies \eqref{q_odd_convolution}.
\end{proof}

\begin{proposition}
If $n$ is a non-negative integer, then
\begin{equation*}
\sum_{k=0}^n \binom{n}{k} (- 1)^{n-k} \frac{Q_{n-k}(x)Q_k(x)}{x^k} = \sum_{k=0}^n \binom{n}{k} \frac{Q_{n-k}(- x)Q_k (- x)}{x^k}.
\end{equation*}
\end{proposition}
\begin{proof}
By \eqref{Qx_bin_tran}, the sequences $\{(-1)^n Q_n(x),Q_n(-x)\}$ form a binomial transform pair of the second kind. 
Applying Theorem~\ref{main_bt_thm} gives
\[ \sum_{k=0}^n \binom{n}{k} (-1)^k Q_{n-k}(x)Q_k(x) = (-1)^n \sum_{k=0}^n \binom{n}{k} Q_{n-k}(-x)Q_k(-x). \]
The sum on the right is symmetric under the replacement $x\mapsto -x$. Since $n$ is odd, the displayed identity
implies \eqref{q_odd_convolution}.
\end{proof}

In the next application we generalize Identity \eqref{LQ_1}.

\begin{proposition}
If $n$ and $r$ are non-negative integers, then
\begin{equation}\label{lucas_transform_identity}
\sum_{k = 0}^n \binom{n}{k} \frac{L_{rk}}{L_r^k} Q_{n - k} (x) = (- 1)^n \sum_{k = 0}^n \binom{n}{k} \frac{L_{rk}}{L_r^k} Q_{n - k} (- x).
\end{equation}
In particular,
\begin{equation}\label{lucas_bernoulli_identity}
\sum_{k = 0}^{2n+1} \binom{2n+1}{k}\frac{L_{rk}}{L_r^k} B_{2n - k + 1} = 0.
\end{equation}
\end{proposition}
\begin{proof}
The sequence $s_k=L_{rk}/L_r^k$ is self-inverse with respect to the binomial transform of the first kind. Thus, the pair $\{s_k,s_k\}$ is a binomial transform pair of the second kind. Substitution into Theorem~\ref{main_bt_thm} gives \eqref{lucas_transform_identity}.
Putting $x=0$ yields \eqref{lucas_bernoulli_identity}.
\end{proof}

\begin{proposition}
If $n$ is a non-negative integer and $u$ is a complex number that is not a negative integer, then
\begin{equation}\label{Qnu_id}
\sum_{k = 0}^n (- 1)^{n-k} \binom{n}{k} \binom{u}{k}^{- 1} Q_{n - k}(x) 
= (u + 1) \sum_{k = 0}^n \binom{n}{k} \frac{Q_{n - k} (- x)}{u - k + 1}.
\end{equation}
In particular,
\begin{equation}\label{Qnu_id_special}
\sum_{k = 0}^{n - 1} (- 1)^{n-k-1} \binom{n}{k+1} \binom{u}{k+1}^{- 1} B_{n - k - 1}
= n \sum_{k = 0}^{n - 1} \binom{n-1}{k} \frac{B_{n - k - 1}}{u - k }.
\end{equation}
\end{proposition}
\begin{proof}
From \eqref{Qx_bin_tran} we see that $\{Q_n(x),(-1)^n Q_n(-x)\}$ form a binomial transform pair of the second kind.  
Also, the pair $\{\binom{u}{n}^{-1},\frac{u+1}{u-n+1}\}$ is a binomial transform pair of the second kind. The result in \eqref{Qnu_id} 
now follows from Theorem 3.1 in Adegoke's paper \cite{Adegoke0}. Identity \eqref{Qnu_id_special} is a consequence of \eqref{kta4732}.
\end{proof}
\begin{remark}
With $u=n$ and $x=0$ in \eqref{Qnu_id} we get
\begin{equation}\label{not_unusual}
\frac{1}{n+1} \sum_{k=0}^n (-1)^k B_k = \sum_{k=0}^{n} \binom{n}{k} \frac{B_{k}}{k+1}.
\end{equation}
Equation \eqref{not_unusual} may appear unusual at first. But the mystery disappears when we recall \eqref{Bernoulli_conv}. This gives
$$
\sum_{k=0}^n (-1)^k B_k = \sum_{k=0}^n \sum_{j=0}^{k} \binom{k}{j} B_{j} = \sum_{j=0}^n B_{j} \sum_{k=j}^{n} \binom{k}{j} 
= \sum_{j=0}^n \binom{n+1}{j+1} B_{j},
$$
where we used the hockey-stick identity
$$\sum_{k=j}^n \binom{k}{j} = \binom{n+1}{j+1}.$$ 
Note also that
\begin{equation*}
\sum_{k=0}^{n} (-1)^k B_k = \frac32 + 2\sum_{m=1}^{\lfloor n/2\rfloor} (-1)^{m-1} \frac{(2m)!}{(2\pi)^{2m}}\zeta(2m).
\end{equation*}
\end{remark}
\begin{proposition}
If $n$ is a non-negative integer, then
\begin{equation}\label{l7r33o5}
\sum_{k = 0}^n \binom{n}{k} \binom{2k}{k} \frac{Q_{n - k}(x)}{2^{2k}} 
= (- 1)^n \sum_{k = 0}^n \binom{n}{k} \binom{2k}{k}\frac{Q_{n - k}(- x)}{2^{2k}}.
\end{equation}
In particular,
\begin{equation*}
\sum_{k = 0}^{2n+1} \binom{2n+1}{k} \binom{2k}{k} \frac{B_{2n+1-k}}{2^{2k}} = 0.
\end{equation*}
\end{proposition}
\begin{proof}
Apply \cite[Theorem 3.1]{Adegoke0} to the pairs 
$$
\big\{Q_n(x),(-1)^n Q_n(-x)\big\} \qquad\text{and}\qquad \left\{\binom{2n}{n}(-1)^n 2^{-2n},\binom{2n}{n}2^{-2n}\right\}.
$$
The special case follows upon inserting $x=0$ in \eqref{l7r33o5}.
\end{proof}
\begin{remark}
If we replace $x$ with $ix$ in~\eqref{l7r33o5} and apply~\eqref{ubs4960} and~\eqref{jh52ztt} we get
$$
\sum_{k=0}^{n-1} \binom{n-1}{k} \binom{2k}{k} \frac{B_{n - k - 1}}{2^{2k}} 
= (-1)^{n-1} \sum_{k=0}^{n-1} \binom{n-1}{k} \binom{2k}{k}\frac{B_{n - k - 1}}{2^{2k}}.
$$
Consequently, for even $n$, 
$$
\sum_{k = 0}^{2n - 1} \binom{2n-1}{k} \binom{2k}{k} \frac{B_{2n - k - 1}}{2^{2k}} = 0,
$$
and we recover \eqref{teaky75}.
\end{remark}

The following proposition provides an identity involving the Catalan numbers $C_n=\frac{1}{n+1}\binom{2n}{n}$ and the polynomials $Q_n(x)$.
	
\begin{proposition}
If $n$ is a non-negative integer, then
\begin{equation}\label{catalan_transform}
\sum_{k = 0}^n \binom{n}{k}\frac{C_{k + 1}}{2^k}\,Q_{n - k}(x)  
= (- 1)^n \sum_{k = 0}^{\left\lfloor {n/2} \right\rfloor} \binom{n}{2k} \frac{C_k}{2^{2k}}\,Q_{n - 2k}(- x).
\end{equation}
In particular,
\begin{equation}\label{catalan_bernoulli}
\sum_{k = 0}^{n - 1} \binom{n-1}{k}\frac{C_{k + 1}}{2^{k}}B_{n - k - 1} 
= (- 1)^{n - 1} \sum_{k = 0}^{\left\lfloor {n/2} \right\rfloor} \binom{n-1}{2k} \frac{C_k}{2^{2k}} B_{n - 2k - 1}.
\end{equation}
\end{proposition}
\begin{proof}
Write \eqref{bt} in the form
\begin{align}\label{hj3cn2y}
&\sum_{k = 0}^n {\binom{{n}}{k}Q_{n - k} (x)s_k }\nonumber\\
&\qquad = ( - 1)^n \sum_{k = 0}^{\left\lfloor {n/2} \right\rfloor} \binom{{n}}{{2k}} Q_{n - 2k} (- x)\,\sigma_{2k} 
+ (- 1)^n \sum_{k = 1}^{\left\lceil {n/2} \right\rceil} \binom{{n}}{{2k - 1}} Q_{n - 2k + 1} (- x)\sigma_{2k - 1} 
\end{align}
and use the binomial transform pair (see~\cite{sulei23})
\begin{equation*}
s_k = 2^{- k} C_{k + 1}\quad\text{and}\quad \sigma_k = \begin{cases}
 2^{- k} C_{k/2},&\text{$k$ is even;}  \\ 
 0,&\text{$k$ is odd.}  
 \end{cases}
\end{equation*}
Equation \eqref{catalan_transform} follows immediately. The special identity \eqref{catalan_bernoulli} follows by comparing 
the coefficients of $x$.
\end{proof}

\begin{proposition}
If $n$ is a non-negative integer, then
\begin{equation}\label{harmonic_transform}
\sum_{k = 0}^n \binom{n}{k} \frac{2^k H_k}{k + 1} Q_{n - k} (x) = (- 1)^{n - 1} \sum_{k = 1}^{\left\lceil {n/2} \right\rceil} 
\binom{n}{2k - 1} \frac{O_k}{k}\,Q_{n - 2k + 1}(- x).
\end{equation}
In particular,
\begin{equation}\label{harmonic_bernoulli}
\sum_{k = 1}^{n - 1} \binom{n}{k+1}2^{k-1}H_k B_{n - k - 1}
= (- 1)^n \sum_{k = 1}^{\left\lfloor {n/2} \right\rfloor} \binom{n}{2k} O_k B_{n - 2k}.
\end{equation}
\end{proposition}
\begin{proof}
Use the binomial transform pair (see \cite[Proposition 13.4]{Adegoke0})
\begin{equation*}
s_k = \frac{2^kH_k}{k+1} \qquad\text{and}\qquad \sigma_k = \frac{(-1)^k-1}{k+1}\,O_{(k+1)/2}
\end{equation*}
in~\eqref{hj3cn2y}. The identities \eqref{harmonic_transform} and \eqref{harmonic_bernoulli} follow by separating the even and odd indices 
and then comparing the coefficients of $x$.
\end{proof}

\begin{proposition}
If $n$ is a non-negative integer, then
\begin{equation}\label{kthjr8e}
\sum_{k = 0}^n \binom{n}{k} \frac{Q_{n - k}(x)}{k + 1} \sum_{j = 0}^k (- 1)^j B_j = \sum_{k = 0}^n (- 1)^{n-k}\binom{n}{k} \frac{Q_{n - k}(- x)}{k + 1}B_k.
\end{equation}
In particular,
\begin{equation}\label{kthjr8e_special}
\sum_{k = 1}^{n - 1} \binom{n}{k+1} B_{n - k - 1} \sum_{j = 0}^k (- 1)^j B_j
= \sum_{k = 1}^{n - 1} (- 1)^{n-k-1}  \binom{n}{k+1} B_{n - k - 1} B_k.
\end{equation}
\end{proposition}
\begin{proof}
From~\eqref{not_unusual} we recognize the binomial transform pair
\begin{equation*}
s_k = \frac{1}{k + 1}\sum_{j = 0}^k (- 1)^j B_j \quad\text{and}\quad \sigma_k = (- 1)^k \frac{B_k}{k + 1}.
\end{equation*}
which plugged into~\eqref{bt} produces~\eqref{kthjr8e}.
\end{proof}

The following proposition uses a classical identity involving the unsigned Stirling numbers of the first kind, defined by 
$$(z)_p = \sum_{j = 0}^p \unsigned{p}{j} z^j \qquad\text{with}\qquad \unsigned {n}{0}=\delta_{n0}$$
to construct a binomial-transform pair and derive a corresponding identity for the polynomials $Q_n(x)$.

\begin{proposition}
If $m$, $n$, and $r$ are non-negative integers such that $m\le n$, then
\begin{align}\label{w7cgmmf}
&\sum_{k = 0}^n \binom{{n}}{k} Q_{n - k} (x) \sum_{j = r}^m {( - 1)^{j - r} \binom{{j}}{r}k^{j - r} \unsigned{{m}}{j}} \nonumber\\
&\qquad\qquad\qquad = (- 1)^n \sum_{k = 0}^m \binom{{n}}{k} Q_{n - k} (- x) k!\binom{{m}}{k} \unsigned{{ m - k}}{r}.
\end{align}
In particular,
\begin{align*}
&\sum_{k = 0}^{n - 1} \binom{n-1}{k}B_{n - k - 1} \sum_{j = r}^m {( - 1)^{j - r}k^{j - r} \binom{{j}}{r} \unsigned{{ m}}{j}}\\
&\qquad\qquad\qquad\qquad = ( - 1)^{n - 1} \sum_{k = 0}^{n - 1} \binom{{n-1}}{k} \binom{{m}}{k}\unsigned{{m - k}}{r} k! B_{n - k - 1}.
\end{align*}
\end{proposition}
\begin{proof}
Equation (4) of~\cite{shattuck12} can be written as
\begin{equation*}
\sum_{k = 0}^n (- 1)^k \binom{n}{k} k! \binom{m}{k} \unsigned{{m-k}}{r} = \sum_{k = r}^m (- 1)^{k-r} \binom{k}{r} n^{k-r} \unsigned{{m}}{k}, 
\end{equation*}
so that the sequences
\begin{equation}\label{p5zksyq}
s_k = \sum_{j = r}^m (- 1)^{j - r} \binom{j}{r} k^{j - r} \unsigned{{m}}{j} \qquad\text{and}\qquad 
\sigma_k = k! \binom{m}{k} \unsigned{{m - k}}{r} 
\end{equation}
are a binomial transform pair. Substitution into \eqref{bt} gives \eqref{w7cgmmf}. The second identity follows by comparing the coefficients of $x$.
\end{proof}
\begin{theorem}
If $n$ is a positive integer and $(s_n)$ and $(\sigma_n)$ are a binomial transform pair, then
\begin{equation}\label{ivrls60}
\sum_{k=0}^n \binom{n}{k} \big(s_k - (- 1)^n \sigma_k \big) Q_{n - k}(x) = (- 1)^n n x \sum_{k=0}^{n-1} \binom{n-1}{k} B_{n - k - 1} \sigma_k.
\end{equation}
\end{theorem}
\begin{proof}
Using Lemma~\ref{kta4732}, Equation~\eqref{bt} can be written as
\begin{equation*}
\sum_{k = 0}^n \binom{{n}}{k}\,Q_{n - k} (x)s_k = (- 1)^n \sum_{k = 0}^n \binom{n}{k}Q_{n - k} (x)\sigma_k 
+ (- 1)^n x\sum_{k = 0}^{n - 1} (n - k)\binom{n}{k}B_{n - k - 1} \sigma_k.
\end{equation*}
and hence we get~\eqref{ivrls60}.
\end{proof}
\begin{corollary}
If $n$ is a positive odd integer and $(s_k)$ is a self-inverse sequence or if $n$ is a positive even integer and $(s_k)$ is an 
anti-self-inverse sequence, then
\begin{equation}\label{self_inverse_bernoulli}
\sum_{k = 0}^{n} \binom{n}{k} B_{n - k} s_k = 0.
\end{equation}
Equivalently, if $n$ is a positive integer and $(s_k)$ is a self-inverse sequence, then
\begin{equation*}
\sum_{k = 1}^n \binom{2n-1}{2k-1}  B_{2n - 2k} s_{2k - 1} = \frac{n-1}2 s_{2n - 2};
\end{equation*}
while if $n$ is a positive integer and $(s_k)$ is an anti-self-inverse sequence, then
\begin{equation*}
\sum_{k = 0}^{n} \binom{{2n}}{2k}B_{2n - 2k}s_{2k} = n s_{2n - 1}.
\end{equation*}
\end{corollary}
\begin{proof}
If $(s_k)$ is self-inverse, then we may take $\sigma_k=s_k$ in Theorem~\ref{main_bt_thm}; if it is anti-self-inverse, then we take 
$\sigma_k=-s_k$. The left-hand side of \eqref{ivrls60} vanishes in the respective parity cases. Since $n>0$, the right-hand side
then gives \eqref{self_inverse_bernoulli}. The two equivalent forms follow by separating the even and odd indices in 
\eqref{self_inverse_bernoulli}, respectively, and using the standard Bernoulli-number identities.
\end{proof}
\begin{corollary}
If $n$ is a non-negative integer, then
\begin{equation}\label{general_real_part_identity}
\sum_{k = 0}^n \binom{n}{k} \big(s_k - ( - 1)^n \sigma_k \big)\sum_{j = 0}^{\left\lfloor (n - k)/2 \right\rfloor} (- 1)^j \binom{n - k}{2j}
B_{2j} B_{n - k - 2j} x^{j} = 0.
\end{equation}
In particular, if $n$ is an odd integer and $s_k$ is a self-inverse sequence, or if $n$ is an even integer and $(s_k)$ is an anti-self-inverse sequence, then
\begin{equation}\label{self_inverse_generalized}
\sum_{k=0}^n \binom{n}{k}\,s_k\,\sum_{j = 0}^{\left\lfloor (n - k)/2 \right\rfloor} (- 1)^j \binom{n - k}{2j} B_{2j} B_{n - k - 2j} t _{j} = 0,
\end{equation}
where $(t_k)$ is an arbitrary sequence.
\end{corollary}
\begin{proof}
Replace $x$ by $ix$ in~\eqref{ivrls60} and take the real parts on both sides, using Lemma~\ref{s9rmbu9}. This gives
\eqref{general_real_part_identity}. In the stated parity cases, the binomial transform relation gives $\sigma_k=(-1)^n s_k$, 
and hence \eqref{self_inverse_generalized}.
\end{proof}

Theorem \ref{main_bt_thm} can be used to obtain many additional interesting results by choosing known binomial transform pairs from
Gould's book \cite{Gould}, Boyadzhiev's book \cite{Boyadzhiev}, and other sources. Further results can also be derived by
applying \eqref{px3xaat} and \eqref{hjzhmaq} after replacing $x$ by $ix$ in identities involving $Q_n(x)$. We conclude
this section with a final example.
\begin{proposition}
If $n$ is a non-negative integer and $(s_n)$ is a sequence of complex numbers, then
\begin{align}\label{o29sfba}
\sum_{k = 0}^n {\sum_{j = 0}^{\left\lfloor {k/2} \right\rfloor } {( - 1)^{k-j} \binom{{k}}{{2j}}B_{2j} B_{k - 2j} s_j } }  = \sum_{k = 0}^n {\binom{{n+1}}{k+1}}\sum_{j = 0}^{\left\lfloor {k/2} \right\rfloor } {( - 1)^j \binom{{k}}{{2j}}B_{2j} B_{k - 2j} s_j } .
\end{align}
In particular,
\begin{equation}\label{wmq8vqt}
\sum_{k = 0}^n (- 1)^k \sum_{j = 0}^{\left\lfloor {k/2} \right\rfloor} \binom{{k}}{{2j}} B_{k - 2j} 
= \sum_{k = 0}^n \binom{n+1}{k+1} \sum_{j = 0}^{\left\lfloor {k/2} \right\rfloor} \binom{{k}}{{2j}} B_{k - 2j}.
\end{equation}
\end{proposition}
\begin{proof}
Setting $u=0$ in \eqref{Qnu_id} gives
\begin{equation}\label{o92tr99}
\sum_{k = 0}^n (- 1)^k Q_k (x) = (n + 1)\sum_{k = 0}^n \binom{n}{k} \frac{Q_k (-x)}{k + 1}.
\end{equation}
Replacing $x$ by $ix$ in \eqref{o92tr99} and taking real parts, using \eqref{px3xaat}, gives \eqref{o29sfba}.
The specialization \eqref{wmq8vqt} follows by taking $s_k=(-1)^k/B_{2k}$.
\end{proof}

\section{Conclusion}
	
In this paper, we have investigated a variety of identities involving the polynomials $Q_n(x)$ and their connections with Bernoulli
numbers and other classical number sequences. Starting from fundamental properties of these polynomials, we have applied two main tools
to establish combinatorial identities and convolution formulas.
	
A central role in our work is played by the binomial-transform relations satisfied by $Q_n(x)$. These relations provide a unified
framework for establishing identities involving arbitrary binomial-transform pairs and, through suitable choices of the underlying sequences, lead to numerous formulas involving Bernoulli numbers, harmonic numbers, Catalan numbers, central binomial coefficients, and Stirling numbers of the first kind. The notions of self-inverse and anti-self-inverse sequences further allow us to obtain vanishing sums and related Bernoulli
convolution identities.
	
We have also explored connections between $Q_n(x)$ and the Fibonacci and Lucas sequences. By combining the relevant generating functions with special values of the polynomials, we derived identities involving Fibonacci and Lucas numbers, including formulas that connect these sequences with Bernoulli numbers and products of Bernoulli numbers. Evaluations at algebraic numbers, in particular at the golden ratio and 
its conjugate, provide another source of identities and reveal additional arithmetic structure in the values of $Q_n(x)$.
	
The results presented here illustrate the versatility of the polynomials $Q_n(x)$ as a tool for generating and organizing
combinatorial identities. Several of the formulas obtained can be viewed as consequences of a small number of basic transformations, 
while others arise from carefully chosen specializations of the parameter or of the auxiliary sequences. This perspective not only provides concise proofs of individual identities but also suggests a systematic way to discover further relations.
	
There remain many possibilities for further investigation. In particular, it would be interesting to identify additional
binomial-transform pairs that yield new identities for $Q_n(x)$, to explore analogous relations involving other recurrence
sequences, and to study the arithmetic properties of special values of these polynomials. We hope that the identities and
methods developed in this paper will provide a useful starting point for such investigations.

\end{document}